\documentclass[11pt]{article}
\usepackage[margin=1in]{geometry}
\usepackage{authblk}
\usepackage[numbers,sort&compress]{natbib}

\usepackage{amsmath,amsfonts,amssymb,amsthm,mathtools,bm}
\usepackage{graphicx}
\graphicspath{{figures/}}
\usepackage{subcaption}
\usepackage{algorithm}
\usepackage{enumitem}
\IfFileExists{algpseudocode.sty}{\usepackage{algpseudocode}}{%
  \usepackage{algorithmic}
  \newcommand{\State}{\STATE}
  \newcommand{\Repeat}{\REPEAT}
  \newcommand{\Until}[1]{\UNTIL{##1}}
  \newcommand{\If}[1]{\IF{##1}}
  \newcommand{\EndIf}{\ENDIF}
}
\usepackage{booktabs}
\usepackage{microtype}
\usepackage{xcolor}
\usepackage[mathlines]{lineno}

\usepackage[colorlinks=true,
  linkcolor=blue,
  citecolor=blue,
  filecolor=blue,
  urlcolor=blue]{hyperref}

\IfFileExists{cleveref.sty}{%
  \usepackage{cleveref}
  \crefname{algorithm}{algorithm}{algorithms}
  \Crefname{algorithm}{Algorithm}{Algorithms}
}{%
  \newcommand{\cref}[1]{\ref{##1}}
  \newcommand{\Cref}[1]{\ref{##1}}
}

\theoremstyle{definition}

\newcommand{\dd}{\,\mathrm{d}}
\newcommand{\bOmega}{\bm{\Omega}}
\newcommand{\mat}[1]{#1}
\newcommand{\mesh}{\mathcal{T}_h}
\newcommand{\sphere}{\mathbb{S}^{2}}
\newcommand{\R}{\mathbb{R}}

\newcommand{\tol}{\varepsilon}

\makeatletter
\renewenvironment{figure}[1][htbp]
  {\@float{figure}[#1]}
  {\end@float}
\renewenvironment{table}[1][htbp]
  {\@float{table}[#1]}
  {\end@float}
\makeatother

\title{Tensor Train Transport Sweeps for Implicit
Multigroup Thermal Radiation Transport}
\author[1]{Ben S. Southworth%
  \thanks{Corresponding author: southworth@lanl.gov}}
\author[1]{Steven Walton}
\author[2]{Pierson Guthrey}
\author[1]{William A. Sands}
\affil[1]{Theoretical Division, Los Alamos National
Laboratory, P.O. Box 1663, Los Alamos, NM 87545, U.S.}
\affil[2]{Lawrence Livermore National Laboratory,
7000 East Avenue, Livermore, CA 94550, U.S.}

\date{}
\begin{document}
\maketitle

\begin{abstract}
Deterministic multigroup thermal radiation transport (TRT) simulations require
substantial memory to store the high-dimensional angular intensity. We develop
an implicit multigroup TRT approach that combines an element-local tensor
train representation of the intensity with the parallel transport sweeps and
second moment acceleration used by robust implicit $S_N$ codes. The method
retains the structure of a classical sweep-based high-order/low-order method.
On each element and each sector of directions with a common sweep ordering,
the intensity is stored as a tensor train over angular indices, element-local nodal
degrees of freedom, and energy groups. A parallel transport sweep solves the
direction--group transport problem on each element, applies a standard local positivity
fixup, and compresses the result before advancing downstream. This ordering
allows the tensor ranks to adapt independently on each element while retaining
the full local transport solves and parallelism of the spatial sweep. The tensor
trains supply closures to an uncompressed second moment system for the coupled
radiation and material energy balance. To make the truncation robust for
multigroup problems, we scale the energy groups using their global norms to
reduce the loss of weak spectral contributions, clip selected tensor reads,
and tie the nonlinear tolerance to the truncation tolerance, with safeguarded
Anderson acceleration. On two-dimensional multigroup, multimaterial
benchmarks, the temperature error relative to the uncompressed method follows
the truncation tolerance approximately linearly over most of the tested range.
Compared with a state-of-the-art uncompressed sweep-based moment method in the
same code, the method reduces peak memory by up to $25\times$ and, at equal
iteration counts, is up to $1.6\times$ faster per time step, scaling to 896 cores.
\end{abstract}

\maketitle

\section{Introduction}\label{sec:intro}

The simulation of time-dependent, multigroup thermal radiation transport
(TRT) poses a number of computational challenges due to the high
dimensionality of the equations, stiffness of the underlying physics,
and nonlinear coupling between the radiation and material energy. In
many applications, TRT is itself coupled to other physics such as
hydrodynamics, where the dynamical timescale of interest is often
orders of magnitude larger than the radiation transport and
absorption-emission timescales. As a result, TRT is typically treated
implicitly in time. In the context of deterministic transport based
on discrete ordinates ($S_N$) in angle, considerable work has
gone into developing efficient implicit integration schemes based on
transport sweeps and acceleration of the stiff coupling between
radiation and material energy, e.g.,
\cite{adams2002fast,park2019multigroup,olivier2026efficient}.
However, even if we can integrate TRT in time with only one or two
sweeps per time step as in
\cite{southworth2024onesweep,southworth2025adaptive}, we are still
left with the cost of storing the full high-dimensional radiation
intensity.
Let $N_x$, $N_\Omega$, and $G$ denote the number of spatial degrees
of freedom, discrete ordinates, and energy groups, respectively.
Storage of the radiation intensity scales as
$\mathcal{O}(N_x N_\Omega G)$, with implicit time integration
typically requiring storage of at least two such arrays, corresponding
to the previous time step and current nonlinear iterate. In 3D
with 100 groups, S$_{16}$ (288 directions), and trilinear elements,
one FP64 copy of angular intensity requires $\approx$1.8~MB per element,
or $\approx$225~TB for a $500\times 500\times 500$ spatial grid.

There has been considerable interest in recent years in applying
low-rank approximations and tensor decompositions to compress the solution
of high-dimensional kinetic equations; see the recent review
\cite{einkemmer2024a} and references therein. One
active area of research is dynamical low-rank (DLR) approximation,
where the evolution of a high-dimensional distribution function
is approximated on a manifold of low-rank functions
\cite{koch2007dlr,ceruti2020unconventional,ceruti2022rankadaptive}.
Low-rank methods have been successfully applied to radiation transport
\cite{peng2019twodimensional,PENG.low.rank.sweep,sands2025transport,kusch2022lowrank}, including the
development of asymptotic-preserving, energy stable, and conservative
methods \cite{einkemmer2022asymptotic,baumann2023energy,sands2025transport,
frank2025asymptotic,patwardhan2025a}. Typically, such methods
approximate the radiation intensity through a low-rank factorization
in space and angle, and integrate in time a set of reduced equations
for the factors of the low-rank representation. An important aspect
of low-rank approximations of kinetic equations is that properties
of the underlying discretization, such as conservation of
macroscopic quantities and positivity of the distribution function,
are not necessarily inherited by the low-rank discretization.

Tensor decompositions such as the tensor train (TT)
decomposition \cite{oseledets2011tt} also provide a natural means of
exploiting low-rank structure. Tensor decomposition methods have been applied to
the solution of steady-state and time-dependent neutron transport
\cite{truong2024a,adak2026hybrid}, as well as to the representation
of discrete transport operators \cite{myers2026tdiga}.
Of particular relevance to this work are recent papers that develop
TT methods for the simulation of gray \cite{gorodetsky2025a} and
multigroup \cite{deshpande2026multigroup} TRT. Building on these
formulations, subsequent work has extended the approach to
block-structured adaptive meshes, with separate TT representations
on each mesh block that allow the compression to adapt to elementwise
solution structure \cite{gorodetsky2026block}; domain decomposition has similarly been combined
with DLR for radiative transfer \cite{brunner2026domain}.
These methods operate directly on a compressed
representation of the intensity and have demonstrated significant
compression and reduction in computational cost, particularly for
problems with a large number of discrete ordinates.
These methods employ an operator-split time discretization, treating streaming explicitly and absorption, emission, and scattering implicitly, with appropriately modified numerical fluxes to recover the optically thick diffusion limit. Although this alleviates stiffness associated with the collision operator, the evolution of the radiation field remains explicit in space and subject to a CFL condition associated with the speed of light. In the context of non-relativistic radiation hydrodynamics, we are interested in integrating TRT implicitly in time, without significantly increasing the cost of an implicit time step compared with a classical $S_N$ discretization.

Two aspects that classical $S_N$ implementations rely on for efficient and robust simulation are the parallel transport sweep and structure preservation built into the nonlinear implicit solve. 
Parallel transport sweeps exploit the acyclic graph ordering of upwind discontinuous spatial discretizations of $\Omega\cdot\nabla$ to solve the linear implicit transport problem over all directions in one concurrent sweep across the mesh. Such an approach only requires computing element-wise inverses, and this approach has been scaled to large meshes \cite{baker1998kba,baker2017modern,adams2019provably}. Despite being computationally expensive, the sweep is highly efficient even compared to advanced multilevel iterative methods, e.g. \cite{hanophy2019parallel}. DLR methods have recognized the importance of the sweep algorithm, and it has been incorporated through octant-wise factorization \cite{PENG.low.rank.sweep} and adaptive selection of discrete ordinates \cite{haut2026efficient}, and low-rank sweeps have been combined with diffusion synthetic acceleration \cite{guo2026rankadaptive,han2026lowrank,guo2026inexact}. Structure preservation is also critical for robust TRT simulations. Discrete energy balance accounts for energy exchanged between radiation and material, while positivity keeps intensity, energy density, and temperature physically admissible, wherein negativities can rapidly induce instabilities or simulation crashes, and naive flooring of negativities can produce nonphysical ``hotspots.'' Both properties require extra attention when the intensity is compressed, and are active areas of research \cite{peng2020holo,baumann2023energy,gorodetsky2025a,deshpande2026multigroup,kormann2026positivity}.

Here we develop a high-order/low-order (HOLO) formulation for implicit multigroup TRT that couples a parallel, element-local TT transport sweep to the nonlinear second moment method (SMM) of \cite{olivier2024consistent,olivier2026efficient}. The goal is to incorporate robust and efficient techniques from classical $S_N$ transport while compressing the angular intensity independently on each element. To do this, we partition ordinates into sectors with a common sweep ordering and define an independent TT over the angular indices, element nodal degrees of freedom, and energy groups of each element--sector pair. On structured meshes in 2D considered here, ordinates are grouped by quadrants of the sphere. We can then use existing machinery of a full parallel sweep, wherein on each element and angular TT object, we reconstruct and solve the full element-wise local transport equations, enforce nonnegativity, and compress the intensity over element spatial, angular, and energy indices before advancing downstream. This ordering retains spatial sweep parallelism and allows the TT ranks to adapt independently on each element. The tensors then supply closures to the uncompressed spatial moment system, which uses existing robust techniques to enforce discrete total energy balance, maintain positivity of temperature and energy density, and accelerate convergence in optically thick regimes \cite{olivier2024consistent,olivier2026efficient}. 

The remainder of the article is organized as follows. \Cref{sec:trt} introduces the multigroup TRT discretization and nonlinear second moment equations. The parallel tensor sweep is described in \Cref{sec:sweep}, and \Cref{sec:tmm} couples it to the moment equations and describes the positivity treatment and nonlinear iteration. One important aspect is a normalization of the intensity across energy groups, so that every group is resolved relative to its own global norm 
(\cref{sec:sweep:group-scaling}). Groups with a small intensity can still matter through the opacity weighted absorption and emission, and a relative truncation of 
the unscaled intensity would discard them. The limited dynamic range of a relative truncation is noted in \cite{deshpande2026multigroup}, but to our knowledge, 
previous TT methods for multigroup TRT truncate the unscaled intensity with a single relative tolerance,  which resolves only the groups which correspond to the largest intensity field values. The proposed TT-TRT framework is demonstrated in \Cref{sec:results} across classical 2D multigroup benchmarks, including a vacuum source, crooked pipe, lattice, and mock Hohlraum. In particular, the new method is competitive with or surpasses a state-of-the-art $S_N$ implementation in terms of runtime and parallel scaling for fixed angular and energy resolutions (ranging from 28\% slower at coarse angle/energy to $1.6\times$ faster at fine angle/energy), while matching in accuracy and yielding $1.5-25\times$ compression of total peak memory. Conclusions are provided in \Cref{sec:conclusions}.

\section{TRT and moment methods}\label{sec:trt}
\subsection{Multigroup TRT}\label{sec:trt:eqs}

Consider the time-dependent TRT and material
temperature equations without scattering,
\begin{subequations}\label{eq:trt}
\begin{align}
  \frac{1}{c}\frac{\partial I}{\partial t} + \bOmega\cdot\nabla I + \sigma(\nu,T)I
    & = \sigma(\nu,T)B(\nu,T), \label{eq:trt-I}\\
  \rho c_v\frac{\partial T}{\partial t}
    & = \int_0^\infty\int_{\sphere}\sigma(\nu,T)\Big(I - B(\nu,T)\Big)\dd\bOmega\dd\nu.
    \label{eq:trt-T}
\end{align}
\end{subequations}
Here $I(\mathbf{x},\bOmega,\nu,t)$ is the specific intensity of photons travelling
in direction $\bOmega$ with frequency $\nu$, $T(\mathbf{x},t)$ is the material
temperature, $c$ is the speed of light, $\rho c_v$ is the volumetric heat capacity,
$\sigma(\nu,T)$ is the absorption opacity, and $B(\nu,T)$ is the Planck function,
whose integral over angle and frequency is $acT^4$ for radiation constant $a$. We
discretise frequency with $G$ groups $[\nu_{g-1/2},\nu_{g+1/2}]$; the group intensity
$I_g = \int_{\nu_{g-1/2}}^{\nu_{g+1/2}}I\dd\nu$ then satisfies
\begin{equation}\label{eq:trt-mg}
  \frac{1}{c}\frac{\partial I_g}{\partial t} + \bOmega\cdot\nabla I_g + \sigma_g(T)I_g
    = \sigma_g(T)B_g(T), \qquad g = 1,\ldots,G,
\end{equation}
with group opacities $\sigma_g$ and group Planck functions $B_g$, and the
material equation \eqref{eq:trt-T} with the frequency integral replaced by a sum
over groups. The radiation energy density and flux are the zeroth and first
angular moments summed over groups,
\begin{equation}\label{eq:moments}
  E \coloneqq \frac{1}{c}\sum_g\int_{\sphere}I_g\dd\bOmega,
  \hspace{5ex}
  \mathbf{F} \coloneqq \sum_g\int_{\sphere}\bOmega I_g\dd\bOmega.
\end{equation}
The difficulty of \eqref{eq:trt-mg} is due to its dimension, scale variation, and dynamic behavior
across multiple regimes, ranging from the optically thin streaming limit in which the intensity is strongly directional to the optically thick diffusion limit, in which the coupling between radiation and material energy is nonlinear and stiff. 

\subsection{Discretization}\label{sec:trt:disc}

We use the $S_N$ method in angle. In two spatial dimensions
the solution is symmetric about the plane of the domain, and we use a product
quadrature of $N$ Gauss--Legendre points in $\mu = \Omega_x\in(-1,1)$ and $N$
points in an azimuthal angle $\varphi\in(0,\pi)$ about the $x$-axis, with
$\Omega_y = \sqrt{1-\mu^2}\cos\varphi$, for $N_\Omega = N^2$ directions in total
($S_{24}$ has 576 directions). Each direction is a tensor product of a polar and
an azimuthal index, which we will use below.
In space we use an upwind discontinuous Galerkin (DG) discretization of
\eqref{eq:trt-mg} with $Q_p$ elements on a mesh $\mesh$, here $p = 1$ with
Gauss--Lobatto nodes and quadrature lumping, so that each quadrilateral element
carries $N_p = 4$ degrees of freedom. Related lumped linear-discontinuous schemes for
one-dimensional TRT were developed and analyzed in the
thick equilibrium-diffusion limit in \cite{morel1996linear}; the thick diffusion
limit of upwind DG transport, and the role of lumping in it, is analyzed in
\cite{larsen1987asymptotic,adams2001discontinuous}.
In time we use semi-implicit backward Euler, where the dependence of opacity on 
temperature is lagged \cite{LARSEN-1988}. For a fixed direction $\bOmega$ and group $g$, 
the resulting equation on element $K$ is a
small linear system in the element's $N_p$ coefficients $\mathbf{u}_K(\bOmega,g)$,
\begin{equation}\label{eq:local-system}
  \mat{A}_K(\bOmega,g)\,\mathbf{u}_K(\bOmega,g) = \mathbf{r}_K(\bOmega,g),
\end{equation}
with
\begin{align}
  \mat{A}_K(\bOmega,g) & = \tau\mat{M}_K + \mat{M}_{K,g}^{\sigma}
    - \sum_{k=1}^{d}\Omega_k\mat{G}_{K,k}
    + \sum_{F\subset\partial K:\,\bOmega\cdot\mathbf{n}_F>0}(\bOmega\cdot\mathbf{n}_F)\mat{M}_{K,F},
    \label{eq:local-matrix}\\
  \mathbf{r}_K(\bOmega,g) & = \tau\mat{M}_K\mathbf{u}_K^{n-1}(\bOmega,g) + \mathbf{b}_{K,g}
    - \sum_{F\subset\partial K:\,\bOmega\cdot\mathbf{n}_F<0}(\bOmega\cdot\mathbf{n}_F)
      \mat{C}_{K,F}\,\mathbf{u}_{K_F^-}(\bOmega,g). \label{eq:local-rhs}
\end{align}
Here $\tau = 1/(c\Delta t)$, $\mat{M}_K$, $\mat{M}^\sigma_{K,g}$ and
$\mat{G}_{K,k}$ are the element mass, opacity weighted mass, and gradient matrices,
$\mat{M}_{K,F}$ and $\mat{C}_{K,F}$ are face mass matrices on $K$ and between
$K$ and its upwind neighbour $K_F^-$ across face $F$, and $\mathbf{b}_{K,g}$ is the
emission source $\sigma_gB_g$ projected onto element $K$ (and on a physical inflow
face the upwind coefficients are replaced by the boundary data). Every term in
the last sum is known once the upwind elements of $K$ have been solved, and
ordering the elements so that this holds for all faces is the transport
\emph{sweep}: for a fixed direction and group, the global system can be reordered to be block lower triangular with element blocks, and one sweep applies its inverse exactly with one $N_p\times N_p$ solve per element, angle, and group.

\subsection{The SMM}\label{sec:trt:smm}

Solving \eqref{eq:trt-mg} coupled with the material equation by alternating
between $I$ and $T$ is referred to as source iteration, which
converges rapidly in optically thin
regions but stalls in optically thick ones, which motivated diffusion synthetic and grey
acceleration \cite{larsen1982unconditionally,morel1985synthetic,adams2002fast}. Moment methods,
which originate in the quasidiffusion method \cite{goldin1964quasi}, accelerate the
iteration by coupling the transport equation to a low order (LO) system for the
moments of $I$, which captures the stiff diffusion limit, while the high order
(HO) transport equation provides closures for the LO system
\cite{park2013efficient,chacon2017holo,anistratov2019stability,anistratov2021multilevel,anistratov2021frequency,olivier2024consistent,olivier2026efficient,southworth2024onesweep}. Here we
use the SMM \cite{olivier2023highorder}, which adds the moment closure as an additive
correction to a diffusion-like LO system,
\begin{subequations}\label{eq:lo}
\begin{align}
  \frac{\partial E}{\partial t} & = -\nabla\cdot\mathbf{F} - c\sigma_E E + ac\sigma_P T^4,
    \label{eq:lo-E}\\
  \frac{1}{c}\frac{\partial\mathbf{F}}{\partial t} & = -\frac{c}{3}\nabla E
    - \sigma_R\mathbf{F} + \mathcal{R}(I,T), \label{eq:lo-F}\\
  \rho c_v\frac{\partial T}{\partial t} & = -ac\sigma_P T^4 + c\sigma_E E,
    \label{eq:lo-T}
\end{align}
\end{subequations}
where the consistency term
\begin{equation}\label{eq:smm-res}
  \mathcal{R}(I,T) \coloneqq \sum_g\Big(\sigma_R - \sigma_g\Big)\int_{\sphere}\bOmega I_g\dd\bOmega
    + \nabla\cdot\sum_g\int_{\sphere}\Big(\tfrac{1}{3}\mathbf{I} - \bOmega\otimes\bOmega\Big)I_g\dd\bOmega
\end{equation}
collects the difference between the exact first moment of \eqref{eq:trt-mg} and
its diffusion approximation, and the gray opacities are the energy, Planck and
Rosseland weighted means
\begin{equation}\label{eq:collapse}
  \sigma_E \coloneqq \frac{\sum_g\sigma_g\int I_g\dd\bOmega}{\sum_g\int I_g\dd\bOmega}, \hspace{4ex}
  \sigma_P \coloneqq \frac{\sum_g\sigma_g B_g}{\sum_g B_g}, \hspace{4ex}
  \sigma_R \coloneqq \frac{\sum_g\partial_T B_g}{\sum_g\sigma_g^{-1}\partial_T B_g}.
\end{equation}
If the LO moments equal the corresponding moments of the HO intensity, the
diffusion terms cancel against $\mathcal{R}$ and \eqref{eq:lo} is the exact
zeroth and first moment of \eqref{eq:trt-mg}. The LO system is discretised
independently of the HO equation, here with a local discontinuous Galerkin (LDG)
method \cite{olivier2024consistent}, and the HO intensity enters only through
\eqref{eq:smm-res} and \eqref{eq:collapse}. In particular, the LO system, not the
HO equation, carries the discrete conservation of total (radiation plus material)
energy.

For an implicit time step, the HO and LO equations are coupled by an outer
nonlinear iteration. Given a temperature iterate $T^k$ at the new time level, one
outer iteration evaluates the opacities and emission at $T^k$, performs one
transport sweep for every group and direction to obtain $I^{k+1}$, forms the
closures \eqref{eq:smm-res}--\eqref{eq:collapse} from the moments of $I^{k+1}$,
and solves the nonlinear LO system \eqref{eq:lo} for $\{E^{k+1},\mathbf{F}^{k+1},
T^{k+1}\}$ by an inner iteration (local Newton solves of the material energy
balance and LDG linear solves for $\{E,\mathbf{F}\}$). This is the fully implicit
moment method of \cite{olivier2026efficient}; at convergence of the outer iteration
the moments of the HO and LO solutions agree. The one-sweep semi-implicit-explicit
variant of \cite{southworth2024onesweep} performs a single outer iteration, and
the tensor sweep developed below applies to both.

\section{A tensor sweep}\label{sec:sweep}

The objective of the tensor sweep is to store the intensity in an
element-local compressed representation while retaining a classical
upwind spatial sweep. We wish to emphasize that the global mesh-element index is \emph{not} a tensor mode.
Instead, each element stores a small number of TTs over angular indices,
the element-local DG nodal degrees of freedom, and energy groups. The sweep retains
the causality, element-local solves, and spatial parallelism of a
conventional $S_N$ implementation. This choice has several consequences that we exploit below. First, the tensors do not span elements or distributed mesh partitions.
Each element can therefore use independent tensor ranks, so that complex
angular or spectral structure near a material interface does not require
increasing the ranks throughout the domain. Consequently, the method is immediately amenable to large-scale simulations and coupled physics, without requiring parallel tensor algebra. Second, the inverse of the transport operator is applied by one sweep rather than a global iterative tensor solve, which can be built on top of existing parallel sweep implementations with a modest abstraction. In addition, every local solve is available in full physical space before it is compressed, which allows positivity to be enforced locally (\cref{sec:tmm:positivity}).

\subsection{Ordinate sectors}\label{sec:sweep:sectors}

A transport sweep visits the pairs (element, direction) in an order such that the
upwind neighbours of every element have been solved for that direction. To sweep
tensors over many directions at once, we partition the quadrature into sectors in
which the sign of $\bOmega\cdot\mathbf{n}_F$ is the same for every direction of
the sector and every face $F$. On meshes with axis-aligned faces these are the
quadrants of the direction sphere in two dimensions ($\operatorname{sign}\mu$ and
$\operatorname{sign}\cos\varphi$) and the octants in three. With the product
quadrature of \cref{sec:trt:disc}, a quadrant of $S_N$ holds an
$\tfrac{N}{2}\times\tfrac{N}{2}$ grid of polar and azimuthal indices. The tensor
sweep visits element--sector pairs $(K,o)$ of an element $K$ and a sector $o$, and
the dependency graph between them is the sweep graph of the uncompressed method collapsed over the
directions of each sector, so that all directions of a pair have the same upwind
elements. Note that this grouping of ordinates is quite natural on structured meshes, but on general
unstructured meshes the sign of $\bOmega\cdot\mathbf{n}_F$ can change within an
octant. Then one would have to subdivide the sectors by the face normal signs or accept
an approximate block sweep, which we do not consider here. 
Additionally, curved high-order meshes can introduce cycles
in the upwind dependency graph; these can be treated by
lagging selected upwind couplings \cite{haut2019sweep}.

\subsection{Local tensor, solve, and compression}\label{sec:sweep:solve}

On element $K$ and sector $o$, collect the local DG coefficients of all directions and
groups of the sector in the four-way array
\begin{equation}\label{eq:element-tensor}
  \mathcal{U}_{K,o} \in \R^{n_\varphi\times n_\mu\times N_p\times G},
  \qquad\text{where }
  u_{K,j}(\bOmega_{ab},g) \coloneqq (\mathcal{U}_{K,o})_{a,b,j,g},
\end{equation}
indexed by the azimuthal index $a$ and polar index $b$ of the direction within
the sector, the nodal degree of freedom $j$, and the group $g$. We store
$\mathcal{U}_{K,o}$ as a TT \cite{oseledets2011tt},
\begin{equation}\label{eq:tt}
  (\mathcal{U}_{K,o})_{a,b,j,g} \approx
  \sum_{\alpha_1=1}^{r_1}\sum_{\alpha_2=1}^{r_2}\sum_{\alpha_3=1}^{r_3}
  \mathcal{G}^{(\varphi)}_{1,a,\alpha_1}\,\mathcal{G}^{(\mu)}_{\alpha_1,b,\alpha_2}\,
  \mathcal{G}^{(x)}_{\alpha_2,j,\alpha_3}\,\mathcal{G}^{(g)}_{\alpha_3,g,1},
\end{equation}
with cores of size $r_{k-1}\times n_k\times r_k$, so that the element tensor stores
$n_\varphi r_1 + r_1n_\mu r_2 + r_2N_pr_3 + r_3G$ values instead of
$n_\varphi n_\mu N_pG$ (note the $(x)$ superscript corresponds to core over nodal element DOFs). The nodal mode is small ($N_p = 4$ in 2D) and is kept as a mode
of the train rather than storing one train per nodal degree of freedom; the
directions are split into an azimuthal and a polar mode following the product
structure of the quadrature. Separate sector tensors, rather than one tensor over
the whole sphere, exactly respect the different sweep orderings and allow the
intensity to be discontinuous between sectors without increasing the rank.

When the pair $(K,o)$ is visited, the tensors of its upwind elements are available as TTs. For
every direction $\bOmega_{ab}$ of the sector and every group $g$, we expand the
incoming face traces of the upwind tensors at $(a,b,g)$, assemble the right hand
side \eqref{eq:local-rhs}, and solve the local dense $N_p\times N_p$ system
\eqref{eq:local-system} exactly. These $n_\varphi n_\mu G$ independent local solutions fill the
dense element array $\mathcal{U}_{K,o}$ \eqref{eq:element-tensor}. Once all local solves are complete, the element array is compressed into a
TT \eqref{eq:tt} using the TT-SVD, which discards, in each unfolding,
singular values below $\tol$ times the largest. We refer to $\tol$ as
the truncation tolerance throughout. One could avoid forming the dense element array by building the TT directly from
selected entries with TT cross approximation \cite{oseledets2010ttcross}, treating
$(a,b,g)\mapsto\mat{A}_K(\bOmega_{ab},g)^{-1}\mathbf{r}_K(\bOmega_{ab},g)$ as a black
box function. However, the dense local
solves of an element tensor are cheap, their memory is bounded, and having every local
solution available is what allows the fixup of \cref{sec:tmm:positivity}. The
savings of the tensor sweep are therefore in memory, not in the number of local solves.
When truncating, the TT-SVD is computed left to right. The truncated left
singular vectors of each unfolding $\mat{C}$ are obtained from an eigendecomposition
of the smaller of the Gram matrices $\mat{C}\mat{C}^T$ and $\mat{C}^T\mat{C}$. In our experiments, this approach was three to four times faster than an SVD of $\mat{C}$ for these short and wide unfoldings, but lost accuracy in the smallest singular values, as forming the Gram matrix squares the condition number. If $\tol < 10^{-6}$, we instead use the divide-and-conquer SVD.

\subsection{Group scaling}\label{sec:sweep:group-scaling}

In practice, group intensities $I_g$ may differ by many orders of magnitude, and a relative truncation of the element tensor would lead to discarding groups whose intensity field is less than order $\epsilon$ relative to the maximum of the intensity field. Such groups may still matter through the opacity weighted moments in \eqref{eq:collapse}.
We therefore compress the scaled tensor with entries
$u_{K,j}(\bOmega_{ab},g)/s_g$, with one scale $s_g$ per group, common to all
elements and MPI ranks. The ideal scale is the global $\ell^2$ norm of group $g$
of the solution,
\begin{equation}\label{eq:group-norm}
\|\mathbf{u}_g\| = \Big(\sum_{K,o}\big\|\mathcal{U}_{K,o}(:,:,:,g)\big\|^2\Big)^{1/2},
\end{equation}
summed over all elements, sectors and MPI ranks. With $s_g = \|\mathbf{u}_g\|$,
every group has unit norm in the scaled solution, so no group is negligible
relative to the others in the solution as a whole, and each is resolved to about
$\tol$ relative to its own size. Since \eqref{eq:group-norm} is only known after
the sweep, each sweep uses the norms of the previous solution, as described
below. We balance using global rather than element-local norms because the groups enter the moments and the LO system through global quantities.

Computing the scaling factors adds little work to the sweep. Since the local problems are linear, it
suffices to divide the right hand side of every local solve by $s_g$. Upwind
traces are expanded from tensors that are already stored in scaled form, so the
local solve returns the scaled solution directly. The scale is multiplied back in
every contraction, including the moments \eqref{eq:tt-moment}. During the sweep, norms
\eqref{eq:group-norm} are accumulated, with each thread summing the
squares of the dense local solutions of every group before they are compressed,
and after the sweep a single reduction over the MPI ranks gives the global norms.

The group scales $\{s_g\}$ of each tensor sweep are the group norms computed in the preceding sweep, whether of the previous outer iteration or, for the first sweep of a time step, of the last sweep of the previous step. For the very first timestep and sweep of a simulation, before
any solution exists, we use an infinite medium estimate. Without the streaming
terms, the element-local system \eqref{eq:local-system} reduces to
$(\tau\mat{M}_K + \mat{M}^\sigma_{K,g})\mathbf{u} = \mathbf{r}$, and replacing
$\mat{M}^\sigma_{K,g}$ by $\bar\sigma_{K,g}\mat{M}_K$, with $\bar\sigma_{K,g}$ the
opacity of group $g$ averaged over $K$, each element absorbs its own source,
$\mathbf{u}\approx\mat{M}_K^{-1}\mathbf{r}/(\bar\sigma_{K,g}+\tau)$. We use
\[
s_g^2 = \sum_{K}\sum_{\bOmega}\frac{\|\mathbf{r}_K(\bOmega,g)\|^2}{(\bar\sigma_{K,g}+\tau)^2},
\]
omitting $\mat{M}_K^{-1}$, which is the same for every group. After each sweep we
compare the scales with the computed norms through the ratios
$\rho_g = \|\mathbf{u}_g\|/s_g$. A group whose ratio lies a factor of ten below
the largest loses about one digit relative to the others, so if the ratios spread
by more than a factor of ten, the sweep is repeated with the updated scales. With
scales computed during the most recent sweep, this is rarely needed. In the full length runs
of \cref{sec:results}, only one sweep in more than ten thousand was repeated.
A group whose right hand side is exactly zero on every element, and hence whose exact solution is zero, is multiplied back with scale zero, so that it does not pick up truncation error from the other groups through the shared group core.

It is worth noting that balancing the global norms does not balance the groups within an individual
element, where their relative sizes can differ from the global ones.
Normalizing every group of each element-local tensor before truncation would balance
them locally, without global norms. However, we found such an approach to significantly increase rank in elements where some
groups are negligible. E.g., for the 17 group lattice problem of \cref{sec:results} it required nine times the storage of the global scaling at the same error, and we do not use it.

\subsection{Moments, time source and storage}\label{sec:sweep:lean}

The LO system needs only moments of the intensity, which we contract directly from
the cores without expanding the tensors. For example, the group scalar flux of
element $K$ and sector $o$ is
\begin{equation}\label{eq:tt-moment}
  \phi_{K,j,g} = s_g\sum_{\alpha_1,\alpha_2,\alpha_3}
    \Big(\sum_{a,b}w_{ab}\,\mathcal{G}^{(\varphi)}_{1,a,\alpha_1}\mathcal{G}^{(\mu)}_{\alpha_1,b,\alpha_2}\Big)
    \mathcal{G}^{(x)}_{\alpha_2,j,\alpha_3}\mathcal{G}^{(g)}_{\alpha_3,g,1},
\end{equation}
summed over the sectors, with quadrature weights $w_{ab}$; the first moments and
the gray second moment for \eqref{eq:smm-res} replace $w_{ab}$ by $w_{ab}\Omega_k$
and $w_{ab}\Omega_k\Omega_l$. The weighted angular contraction couples only the
first two cores.
Similarly, the time source $\tau\mat{M}_K\mathbf{u}_K^{n-1}$ in \eqref{eq:local-rhs} is
evaluated per element and sector from the tensors of the previous time step, and the energy
balance diagnostics are contracted from the tensors. In this lean mode, the full global 
intensity is never stored as a dense array; dense element–sector arrays are formed temporarily during the sweep. 
The method stores the element tensors of the
current iterate and of the previous time step, the LO moments, and the local
matrices of the sweep. The memory of the intensity is then
\begin{equation}
  2\sum_{(K,o)}\big(n_\varphi r_1 + r_1n_\mu r_2 + r_2N_pr_3 + r_3G\big)
  \quad\text{versus}\quad 2N_xN_\Omega G
\end{equation}
values for the uncompressed method, where the ranks depend on the element and sector.

\subsection{Implementation}\label{sec:sweep:parallel}

The tensor sweep uses the same sweep scheduler as the uncompressed sweep of Allium
\cite{allium}. The sweep graph over the element--sector pairs $(K,o)$ is processed in wave fronts of independent pairs, with MPI communication between wave fronts. Pairs of a wave front are distributed over OpenMP threads with a dynamic schedule, and the local solves of each pair run as OpenMP tasks, one per direction. For the TT sweep, the TT
cores are communicated between MPI ranks. Because an element--sector pair holds all
directions of a sector, a wave front has far fewer pairs than the uncompressed sweep has
element--direction pairs (2 to 6 per MPI rank in our runs against roughly 180). This leads to different optimal splittings of MPI ranks and OpenMP threads, but overall we see minimal difference in performance of the TT sweep and the uncompressed sweep, with the smaller wavefronts seemingly compensated for by the TT compression. 

\subsection{Comparison with a global tensor solver}\label{sec:sweep:global}

Implicit time stepping of TRT requires the solution of a
linear transport system at every time step. If the intensity is represented as a single tensor over space, angle and energy, possibly with quantized spatial modes, this system must be solved directly in tensor format, and one of the most widely used solvers for this is the alternating minimal energy method (AMEn) \cite{dolgov2014amen}, which has also been applied to discrete transport systems
\cite{truong2024a,adak2026hybrid}. Here we compare the tensor sweep with AMEn
applied to the same discrete system. AMEn updates the cores of the solution TT one at a time, in
alternating passes from the first core to the last and back. At each core it
solves the Galerkin projection of the linear system onto the current bases of
all other cores, and enriches the core with a low-rank approximation of the
residual to adapt the ranks. To compare the two approaches on equal terms, we apply AMEn to the same
discrete problem the sweep solves: one transport solve $\mat{H}\boldsymbol{\psi} =
\mathbf{b}$ with the upwind DG discretization of \cref{sec:trt:disc}. 
The AMEn solution is a global TT over azimuth, polar angle,
a single unquantized index containing all spatial degrees of freedom,
and energy group. This representation imposes a global low-rank
separation between the spatial and other indices, whereas the tensor
sweep uses independent element-local representations. The operator
$\mat{H}$ is a TT matrix whose spatial cores are the sparse DG matrices, stored in
sparse format, and the projected local systems are solved by GMRES applied
matrix-free through the cores, without assembling them. We use the AMEn implementation of the BoBa library \cite{bobalibrary}, with
residual enrichment ranks 4 and 8, with and without left preconditioning by the
element block Jacobi matrix $\mat{P}$ of the inverse element blocks
$\mat{A}_K(\bOmega,g)^{-1}$ (AMEn then solves $\mat{P}\mat{H}\boldsymbol{\psi} =
\mat{P}\mathbf{b}$). Up to 40 AMEn iterations are run, with a relative residual tolerance of
$10^{-6}$, and for each problem we report the fastest of these four configurations.
The tensor sweep uses the truncation tolerance $\tol = 10^{-6}$. Both run on one
core, and the time to assemble the global TT operator is not included in the data for AMEn.

\Cref{tab:amen} compares AMEn and the tensor sweep for one- and two-dimensional problems of
increasing size, and with and without a time absorption term. With time absorption, AMEn converges in a handful of sweeps on small
one-dimensional problems, but the sweep remains one to two orders of magnitude faster. The relative time grows with the mesh and in two dimensions, to several hundred, because the cost
of the sweep is linear in the number of elements, while AMEn needs more sweeps and
larger ranks as the problem grows. Without time absorption, AMEn needs thousands of
times the time of the sweep or does not reach the tolerance within 40 sweeps, while
one sweep solves every problem exactly up to the truncation. Element block Jacobi
preconditioning reduces the number of AMEn sweeps but raises the TT ranks of the
preconditioned operator, so that each sweep becomes several times more expensive;
it pays off only in the hardest one-dimensional cases. 

\begin{table}[!htb]\centering\small
  \caption{AMEn iterations and time relative to one sweep to reach a relative residual of $10^{-6}$ on the global TT system of one transport solve, across four AMEn configurations. Time absorption is the coefficient $\tau$ of the local systems \eqref{eq:local-system} set to 10 (time-dependent) or 0
  (steady).}\label{tab:amen}
  \begin{tabular}{llccc}
  \toprule
  problem & elements & time absorption & AMEn iterations & time AMEn / sweep \\
  \midrule
  1D & 16  & yes & 3--4   & 12--47 \\
  1D & 64  & yes & 6      & 23--92 \\
  1D & 256 & yes & 22--32 & 148--569 \\
  \midrule
  1D & 16  & no  & 11--13 & 62--270 \\
  1D & 64  & no  & 20--28$^{a}$ & 3100--4000$^{a}$ \\
  1D & 256 & no  & \multicolumn{2}{c}{not converged in 40 iterations$^{b}$} \\
  \midrule
  2D & $8^2$, $16^2$ & yes & 4--14 & 113--593 \\
  2D & $8^2$, $16^2$ & no  & 6--19 & 234--916 \\
  \bottomrule
  \multicolumn{5}{l}{\footnotesize $^{a}$ three of four problems; the fourth reached $10^{-5}$ after 34 iterations and
  $7.7\times10^{-6}$ after 40.}\\
  \multicolumn{5}{l}{\footnotesize $^{b}$ residual $4\times10^{-2}$ to $9\times10^{-2}$.}\\
  \end{tabular}
\end{table}

The growth of the AMEn iteration counts and run times with the mesh size, and
without time absorption, reflects the conditioning of the local spatial problems.
On the spatial core, we essentially solve multiple transport problems over the
whole spatial mesh with GMRES and at most element block Jacobi
preconditioning, which treats the coupling within an element but not the
streaming between elements. With a finer mesh or without the time absorption,
streaming dominates, the conditioning of the transport operator worsens, and so
does the convergence of the inner GMRES iteration. This is consistent with our
observations that most of the time in a TRT AMEn solve is spent in the local
GMRES solves. The natural preconditioner for streaming is the sweep itself. However, in the low-rank setting, the projected spatial systems solved by AMEn can mix various directions with different upwind orderings which can destroy the block triangular exploited by the conventional transport sweep.

\section{Tensor moment methods}\label{sec:tmm}

Replacing the uncompressed sweep in the moment method of \cref{sec:trt:smm} by the
tensor sweep is straightforward in principle: the sweep produces element tensors
instead of an uncompressed intensity, and the closures are contracted from the tensors.
In practice, the truncation introduces two new difficulties. First, the TT
approximation of a nonnegative element solution is not nonnegative, and negative
values feed back into the sweep, the time source and the LO system. Second, the
truncation error acts as noise in the outer fixed point iteration, which requires extra care in aspects like fixed-point iterations (only fixed up to truncation error) and stopping tolerance (what stopping tolerance can be reached with truncation error introduced). In this section we describe several pieces that
altogether give a robust method, in the order they enter one outer iteration. The
complete time step is summarized in \cref{alg:step}, and the final configuration
used in all results in \cref{tab:config}.

\begin{algorithm}[!htb]
\caption{One time step of the tensor moment method.}\label{alg:step}
\begin{algorithmic}[1]
\State Given the element tensors $\mathcal{U}^{n-1}$ and $\{E,\mathbf{F},T\}^{n-1}$; set $T^0 = T^{n-1}$, $k = 0$.
\Repeat
  \State Evaluate opacities and emission at $T^k$; update group scales $s_g$.
  \State Tensor sweep (\cref{sec:sweep}): for every element--sector pair $(K,o)$, read and clip the inflow traces
         and the time source, solve and fix up every local system, compress.
  \State Contract moments and closures from the tensors; clip the group energy densities.
  \State Solve the LO system \eqref{eq:lo} for $\{E,\mathbf{F},T\}^{k+1}$.
  \State Outer test on $\|T^{k+1}-T^{k}\|/\|T^{k+1}\|$; Anderson update of $T^{k+1}$, or Picard fallback on stall.
  \State $k \gets k+1$
\Until{converged, or stalled under Picard}
\If{the step stalled above $10^{-3}$}
  \State Restore the state at $t^{n-1}$ and take the step in two halves.
\EndIf
\State Keep $\mathcal{U}^{n}$ as the time source of the next step.
\end{algorithmic}
\end{algorithm}

\subsection{Positivity}\label{sec:tmm:positivity}

Positivity of temperature and angular intensity is an important physical property to maintain, as negative values can rapidly cause divergent nonlinear iterations or nonphysical solutions. Standard finite element methods have robust fixup techniques to preserve positivity within the sweep and nonlinear HOLO and temperature iteration, e.g. \cite{olivier2026efficient}, and positivity-preserving limiters are well developed for DG discretizations more broadly, e.g. \cite{zhang2010positivity}. Without these, the hohlraum problem of \cref{sec:results}
develops large regions of negative radiation energy, and the outer and inner iterations fail to converge on
many steps for uncompressed and tensor sweeps alike. 
Positivity is thus necessary for measuring, let alone controlling, the tensor error, and we enforce it at every point where the intensity is produced or
read.

\subsubsection{Local solves} A standard zero-and-rescale fixup \cite{yee2019quadratic} for the uncompressed sweep sets
the negative values of each local solution $\mathbf{u}$ of \eqref{eq:local-system} to
zero and rescales the remaining entries:
\begin{equation}\label{eq:fixup}
  \mathbf{u} \gets \frac{\mathbf{1}^T\mathbf{r}}{\mathbf{w}^T\mathbf{u}_+}\,\mathbf{u}_+,
  \qquad \mathbf{w}^T = \mathbf{1}^T\mat{A}_K,
\end{equation}
where $\mathbf{u}_+$ is $\mathbf{u}$ with negative entries set to zero, so that the
element balance $\mathbf{1}^T\mat{A}_K\mathbf{u} = \mathbf{1}^T\mathbf{r}$ (absorption plus
outflow equal to source plus inflow) is retained. The scaling factor is at most
one, so no value grows. Because the tensor sweep solves every direction and group
of an element tensor densely before compressing (\cref{sec:sweep:solve}), the same fixup is
applied to every local solve in the tensor sweep. This is the key difference to tensor methods over
space and angle, which never have access to individual entries of the solution
and cannot enforce positivity locally.

\subsubsection{Clipping tensor reads} The fixup makes every local solve
nonnegative, but the stored object is the truncated tensor, and truncation can reintroduce negative values on the order of $\tol$ times the norm of the element, typically in cold cells (i.e., cells with small temperatures). A tensor cannot be clipped entrywise, so we clip when the
tensors are read. There are three such read paths:
\begin{enumerate}[nosep]
  \item the inflow traces expanded from the upwind tensors when assembling
    \eqref{eq:local-rhs};
  \item the time source $\tau\mat{M}_K\mathbf{u}^{n-1}_K$ expanded from the previous
    step's tensors;
  \item the group energy densities contracted from the tensors in
    \eqref{eq:tt-moment} before the LO solve.
\end{enumerate}
In each case negative values are set to zero. The first two remove all failures of
the fixup \eqref{eq:fixup}, which occur wherever an element right hand
side sums to a negative value. The third is the
missing piece for a robust outer iteration at loose tolerances. Without it, the
truncation noise of the moments in cold cells leads to nonconverged fixed-point iterations at early time steps, leaving localized errors (one cold cell
heated by 80\%) that decay only slowly. With the moment clip, no step of any run
stalls above the outer tolerance. It should be noted that enforcing positivity generally increases the rank. The fixed up local solutions have kinks in angle and energy where
negative values were zeroed, and the maximum rank of the hohlraum problem at
$\tol = 10^{-6}$ increases from 36 to 51 with the fixup, albeit with significantly better accuracy and robustness. 

Clipping adds local energy when negative values are mapped to zero without redistribution, but, importantly, the total energy is
conserved by the LO equations, which are not modified. The clip changes only the
HO moments that enter the closures \eqref{eq:smm-res}--\eqref{eq:collapse}, and the
energy balance of the tensor runs agrees with that of the uncompressed runs.
We also tested two variants that restore the unclipped balance: (i) rescaling each clipped inflow trace to its original face current, or (ii)
rescaling each local solve to the unclipped element balance. Both fail where
clipping matters, because in cold cells and at fronts the unclipped balance is
itself truncation noise, close to zero or negative, and rescaling to it removes
real inflow (errors increase by one to two orders of magnitude). 

\subsection{Outer iteration}\label{sec:tmm:outer}

Each time step solves the nonlinear HOLO system by an outer fixed point iteration in
the material temperature. Given an iterate $T^k$, the emission is evaluated at $T^k$,
the tensor sweep computes the intensity, its moments give the closures of the second
moment system, and the LO solve returns a new temperature $G(T^k)$. Both the group opacities of the sweep and the collapsed gray opacities of the LO system are updated every outer iteration, at the temperature that is kept, so that the opacities are converged together with the temperature. The plain iteration $T^{k+1} = G(T^k)$ is the standard moment Picard iteration.

We stop the iteration on the relative fixed point residual of the temperature,
\begin{equation}\label{eq:outer-test}
  \frac{\|G(T^k)-T^{k}\|}{\|G(T^k)\|} < \delta .
\end{equation}
With a tensor sweep, truncation perturbs the fixed point map and can
lead to irregular residual histories or stagnation. In our experiments,
demanding a small outer residual at a relatively loose truncation cutoff
increased the iteration cost without measurably improving the temperature
accuracy. With $\delta = 10^{-6}$ and $\tol = 10^{-4}$, for example,
the lattice required about $1.5\times$ as many outer iterations as the
uncompressed method. We therefore tie the outer tolerance to the truncation tolerance,
\begin{equation}\label{eq:outer-tol}
  \delta = \max\left(10^{-6},\, 0.1\,\tol\right).
\end{equation}
This rule relaxes the outer residual tolerance in proportion to the
truncation cutoff for $\varepsilon \ge 10^{-5}$ and retains the baseline
tolerance $10^{-6}$ for smaller cutoffs. It is a practical stopping rule,
rather than a bound on the temperature error. With
\eqref{eq:outer-tol}, no stalls were observed in the reported runs.
At $\tol = 10^{-4}$, relaxing the outer tolerance from $10^{-6}$ to
$10^{-5}$ produced no measurable change in the temperature error
relative to the uncompressed solution (\cref{sec:results}).
Whenever computational costs are compared, we use the same outer
residual tolerance for the tensor and uncompressed methods.

To reduce the number of outer iterations, we accelerate the iteration with Anderson
acceleration (AA) \cite{anderson1965iterative,walker2011anderson} of depth $m = 3$. With residual
$f_k = G(T^k) - T^k$, the accelerated iterate is the combination of the last $m+1$
values of $G$ that minimizes the combined residual in the $\ell^2$ norm. The history
is reset at the start of every time step. AA reduces the iteration counts
substantially, but it is less robust than the Picard iteration, and with a tensor
sweep it must also contend with truncation noise in the residuals, which the least
squares fit can follow. E.g. a naive accelerated step at $\tol = 10^{-3}$ or
$10^{-4}$ raised temperatures by orders of magnitude and injected energy. We
therefore safeguard every accelerated step. An accelerated iterate is accepted only
if it is positive and every temperature degree of freedom lies within a factor                                                 
$1+\theta$ of both its Picard value $G(T^k)$ and its current value $T^k$, with
$\theta = 0.5$; otherwise the iteration takes the Picard step and restarts the
AA history. A singular least squares problem also falls back to a Picard step, and the history
is restarted when the residual grows by more than a factor of two. These safeguards
act on single iterations. In addition, an accelerated iteration can stagnate where
the Picard iteration still converges. We detect stagnation with a stall test, which
triggers when the best residual of the last three iterations is not 1\% below the                                              
best residual before them. When the AA iteration stalls, we discard the
history and continue the time step with Picard iterations and a fresh stall window,
and only a stall of the Picard iteration ends the step.

\section{Numerical results}\label{sec:results}

\begin{table}[t]\centering\small
\caption{Configuration of the tensor moment method used in all results.}\label{tab:config}
\begin{tabular}{lp{0.74\textwidth}}
\toprule
component & choice \\
\midrule
tensor sweep & element--sector pairs, full local solves, TT-SVD (Gram, BDCSVD below $10^{-6}$), group scaling \\
positivity & zero and scale fixup of every local solve \eqref{eq:fixup}; clip inflow traces, \\
           & time source and group energy densities; LO energy floor \\
outer test & $\|T^{k+1}-T^k\|/\|T^{k+1}\| < \delta$, $\delta = \max(10^{-6}, 0.1\,\tol)$ \\
acceleration & Anderson, depth 3, limiter $\theta = 0.5$, Picard fallback on stall (window 3, 1\%) \\
\bottomrule
\end{tabular}
\end{table}

In this section we demonstrate three properties of the tensor moment method. First,
the TT representation compresses the full $S_N$ intensity by orders of magnitude
while its error is controlled by the truncation tolerance. Second, this holds for
multigroup, multimaterial problems of the kind that motivate production TRT codes,
with near-void regions, optically thick walls, opacities with edges and lines, and
strongly anisotropic, spectrally varying radiation fields. Third, the method is about as
fast as, and on problems that fill a node faster than, a state-of-the-art sweep-based moment method, and it scales
on distributed memory machines like one. Much of the tensor literature for
transport considers gray or one-dimensional problems, and/or lacks timing comparisons with state of the art methods. Our interest is in closing the gap to
realistic problems and to the methods used in practice.

To make the comparison with classical methods meaningful, the uncompressed and the tensor
methods share everything except the representation of the intensity. Both are
implemented in \emph{allium} \cite{allium}, with the same DG discretization, second moment
method, LO solver, positivity treatment, AA and sweep scheduler, and the uncompressed sweep benefits from the same optimizations as the
tensor sweep (dynamic scheduling of the wave fronts, one opacity evaluation per outer
iteration and a sparse fixed source). The uncompressed method is thus a sweep-based HOLO
method of the kind used in production codes, rather than a reference implementation,
and differences in cost reflect the representation of the intensity alone. Unless
noted otherwise, the tensor method uses the configuration of \cref{tab:config} with
truncation tolerance $\tol = 10^{-4}$, and is implemented with the BoBa library
\cite{bobalibrary}. Wherever the costs of the two methods are compared, both use the
outer tolerance $\delta = 10^{-5}$ of \eqref{eq:outer-tol}, so that they need the same
number of outer iterations per step; uncompressed solutions used only as accuracy
references use $\delta = 10^{-6}$. All runs use Intel Sapphire Rapids compute nodes with 112 cores (for the
parallel scaling study, Xeon Max nodes with EDR InfiniBand); runs on one node use 28 MPI ranks with 4 threads each for the uncompressed method
and 16 MPI ranks with 7 threads for the tensor method, which we found to be the fastest
layouts of each.

\Cref{sec:results:problems} -- \cref{sec:results:scaling} study the method on three known 2D multigroup benchmarks, and a streaming-regime ray effects problem is considered in \Cref{sec:results:rays}.

\subsection{Test problems}\label{sec:results:problems}

\begin{figure}[!thb]\centering
\includegraphics[width=0.75\textwidth]{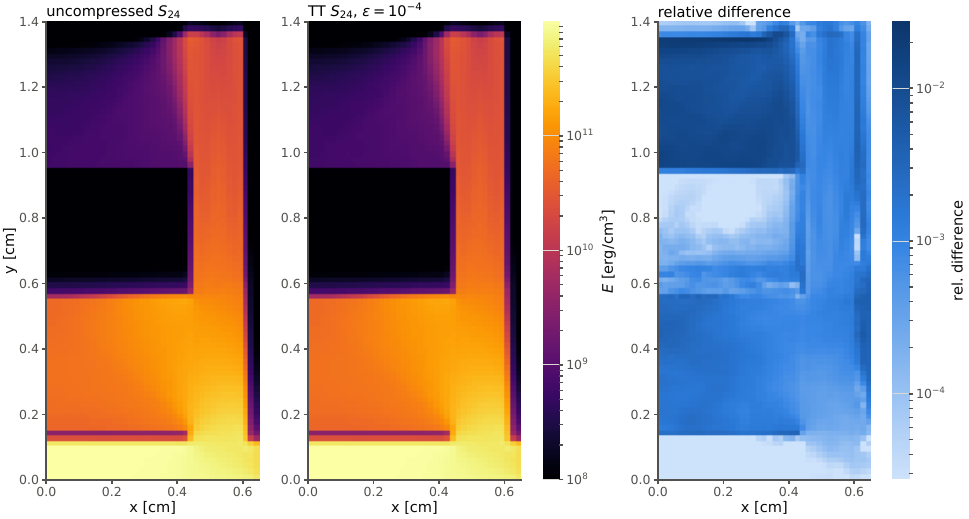}
\caption{Hohlraum at $t = 6$~ns: radiation energy density of the uncompressed and the
tensor ($\tol = 10^{-4}$) method with $S_{24}$, on one colour scale, and their
pointwise relative difference $|E_{\mathrm{TT}}-E_{\mathrm{unc}}|/E_{\mathrm{unc}}$.}\label{fig:maps-hohlraum}
\end{figure}

\begin{figure}[!thb]\centering
\includegraphics[width=0.75\textwidth]{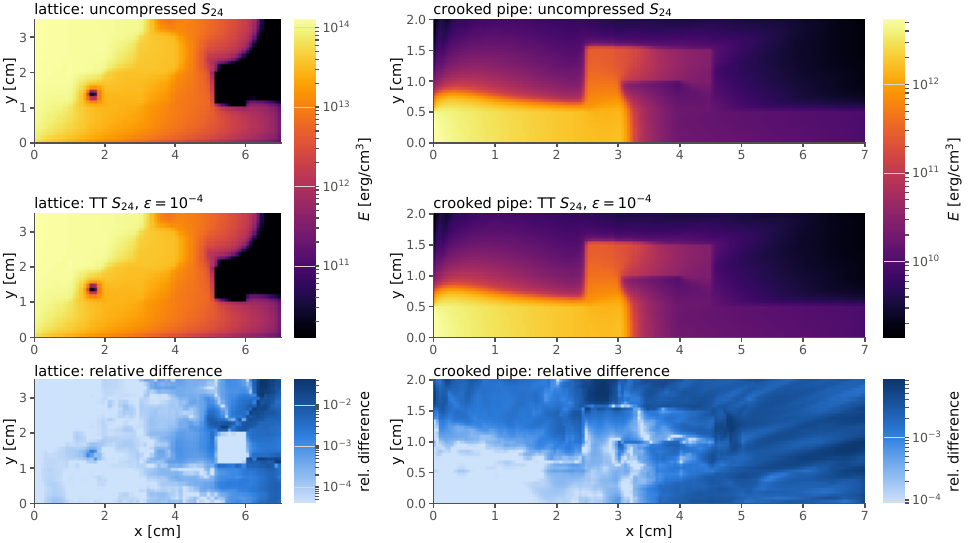}
\caption{Lattice at $t = 15$~ns (left) and crooked pipe at $t = 100$~ns (right):
radiation energy density of the uncompressed and the tensor ($\tol = 10^{-4}$) method with
$S_{24}$, on one colour scale per problem, and their pointwise relative difference
$|E_{\mathrm{TT}}-E_{\mathrm{unc}}|/E_{\mathrm{unc}}$ on its own scale per problem.}\label{fig:maps-lattice-pipe}
\end{figure}

We consider three problems in two spatial dimensions, each with several materials
and a radiation field that varies strongly in angle and energy.

The first is the planar multigroup hohlraum of \cite{hammer2019multidimensional}: a $0.65\times1.4$~cm domain in
which a near-void cavity is enclosed by a dense wall with Fleck--Cummings \cite{fleck1971implicit} opacities
$\sigma \propto \rho\,(1-e^{-E/T})/E^3$, driven by a 300~eV source on the bottom
boundary, with 100 logarithmically spaced groups from $10^{-3}$~eV to 1~MeV. The
cavity is optically thin at all energies, so radiation streams across it and the
wall is heated by radiation arriving from many directions, while the wall itself is
opaque at low energies. The second is the ICF-inspired lattice benchmark of Brunner
\cite{brunner2023lattice}, on the half domain of
\cite{olivier2026efficient}: a $7\times3.5$~cm lattice of hot and cold iron and carbon
blocks in a foam, with edge and line opacities in 17 groups up to 45~keV, heated by a
1~keV inflow on the left boundary and a central block initially at 500~eV. The third
is a multigroup variant of the crooked pipe \cite{gentile2001implicit}, an optically thin pipe that bends
through a thick wall, $7\times2$~cm, with Fleck--Cummings opacities scaled so that
the contrast between wall and pipe is $10^4$ near the peak of a 100~eV Planckian and
a 500~eV source at the entrance of the pipe. Low energy photons are trapped in both
materials while high energy photons stream through the wall, so the solution has
strong angular and spectral structure that differs between the two materials. By
default, we use $S_{12}$ for the hohlraum and $S_8$ for the lattice and crooked pipe,
with 100, 17 and 50 groups, respectively.

\Cref{fig:maps-hohlraum,fig:maps-lattice-pipe} show the radiation energy density of
all three problems computed with $S_{24}$ by the uncompressed and the tensor method, together
with the pointwise relative difference between the two. The two solutions are
indistinguishable at the scale of the solution, and the differences are largest in
cold regions of small energy density, where a relative measure is most sensitive,
and along the streaming paths of the crooked pipe wall, where the field is most
anisotropic. Observe that the difference is spread smoothly over the domain rather
than concentrated in oscillations or negative values, which is the effect of the
local positivity treatment of \cref{sec:tmm:positivity}.

\subsection{Accuracy and choice of tolerance}\label{sec:results:accuracy}

\begin{figure}[thb]\centering
\includegraphics[width=0.9\textwidth]{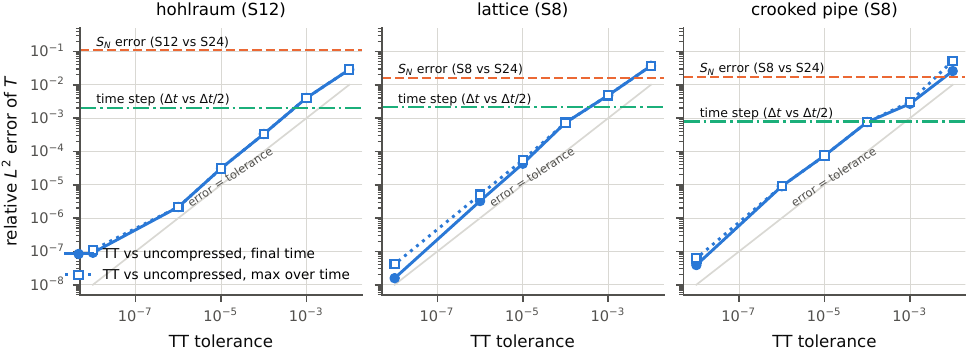}
\caption{Relative $L^2$ temperature compression error of the tensor method against the
uncompressed method with the same quadrature, versus the TT tolerance, at the final time
(solid) and maximized over all output times (dotted). Horizontal lines: angular
discretization error of the uncompressed solution against $S_{24}$, and its sensitivity to
halving the time step, at the final time.}\label{fig:accuracy}
\end{figure}

We first ask how the compression error of the tensor method with respect to the classical uncompressed method depends on the truncation tolerance,
and how it compares with other discretization errors. \Cref{fig:accuracy} shows the relative $L^2$ difference in temperature between
the tensor method and the uncompressed method with the same quadrature, for tolerances
from $10^{-2}$ to $10^{-8}$, over the full length of each run. Results show the difference at the final time and its maximum over 20--30 field outputs uniformly spaced in time.
The two curves nearly coincide, indicating that the final-time errors are
representative of those observed at the sampled output times. Moreover,
the compression error decreases approximately in proportion to the
truncation tolerance over most of the tested range, although the hohlraum
error levels off at the smallest tolerances. These results show that the
truncation tolerance provides a useful empirical measure of the additional
temperature error introduced by compression. For comparison, the horizontal lines mark the
angular discretization error of the default quadrature against $S_{24}$, and the
sensitivity of the uncompressed solution to halving the time step. The angular error is one
to two orders of magnitude larger than the truncation error at $\tol = 10^{-4}$, and
the time step sensitivity is larger than or comparable to it. A tolerance of
$10^{-4}$ thus keeps the compression error below the error of the discretization
that it is applied to, while, as we show next, already compressing the intensity by
orders of magnitude. We use $\tol = 10^{-4}$ for the remainder of the results.

\subsection{Compression and memory}\label{sec:results:memory}

\begin{figure}[!thb]\centering
\includegraphics[width=0.9\textwidth]{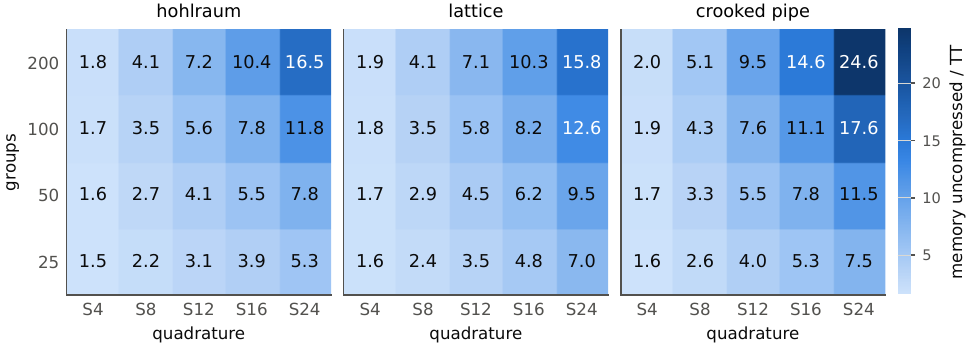}
\caption{Ratio of the peak memory summed over all MPI ranks of the uncompressed method to the tensor method
($\tol = 10^{-4}$) for 50 time steps.}\label{fig:matrix-memory}
\end{figure}

To see how the compression depends on the resolution in angle and energy, we run
each problem on a matrix of 4 group counts from 25 to 200 and 5 quadratures from
$S_4$ to $S_{24}$, on the meshes with 9800 to 22{,}400 elements (about 90 to
200 elements per core) for 50 time steps on one node, so that the largest uncompressed
runs use most of the memory of the node.  Memory is measured as the peak resident set size of each MPI rank, measured in every time step and summed over all MPI ranks. \Cref{fig:matrix-memory} shows the
ratio of the peak memory of the uncompressed method to that of the tensor method, including the LO solver, the moments, the mesh, and MPI. The saving
grows with both the number of groups and the number of directions, which is the
expected behavior, wherein refining angle or energy adds
entries to the uncompressed intensity but adds relatively small amounts of information. In the largest problems, the tensor method
uses $16-25\times$ less memory, and the intensity is
compressed much further, to 1 to 2.5 percent of the uncompressed intensity at $G = 200$ and
$S_{24}$. Because parts of the method
are not tensorized, total memory savings is smaller than angular compression, but overall the tensor method can significantly attenuate the intensity as the memory bottleneck of multigroup $S_N$.

\begin{figure}[!htb]\centering
\begin{subfigure}{0.9\textwidth}\centering
\includegraphics[width=\textwidth]{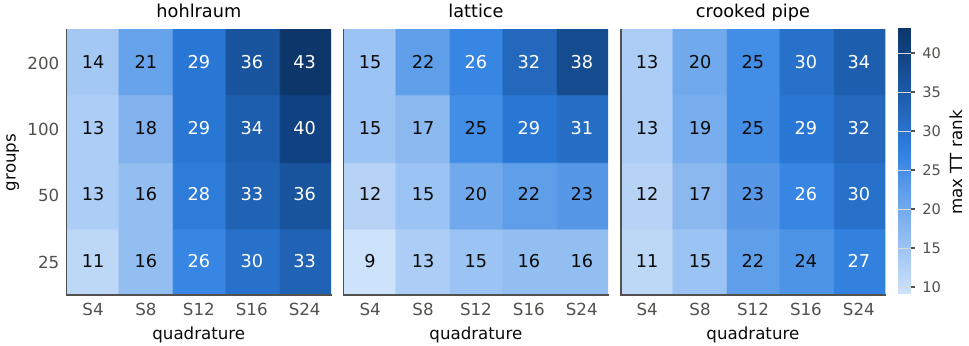}
\caption{maximum TT rank}
\end{subfigure}
\begin{subfigure}{\textwidth}\centering
\includegraphics[width=0.9\textwidth]{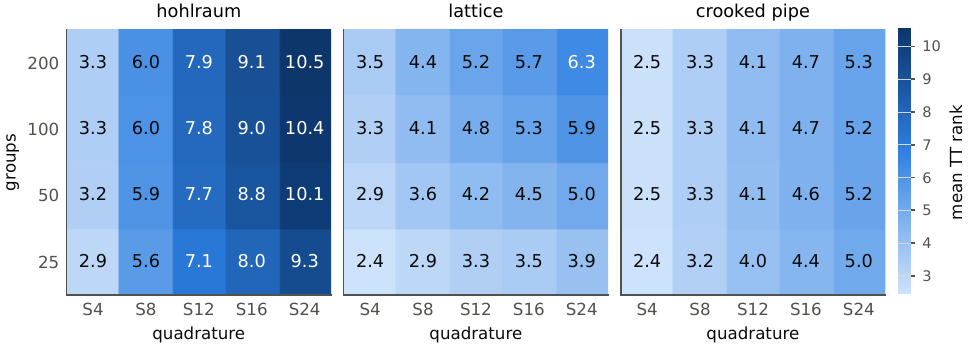}
\caption{mean TT rank}
\end{subfigure}
\caption{TT ranks ($\tol = 10^{-4}$): (a) largest rank
over the element tensors, taken across all sweeps and time steps; (b) mean TT rank over all element tensors at the end of a time step, shown as the maximum observed mean over all time steps.}\label{fig:matrix-rank}
\end{figure}

\Cref{fig:matrix-rank} shows the maximum and mean TT rank over the element tensors, which grow slowly with the number of groups, indicating the energy dependence is highly compressible. Rank grows more noticeably with the
number of directions, especially for the hohlraum, whose cavity carries radiation that streams in all directions. In general, the mean rank is several times smaller than the maximum, as high TT ranks are needed only in a small part of the domain, near material interfaces and radiation fronts.
The crooked pipe has the smallest mean ranks, and, with the largest mesh, the
largest memory saving.

\begin{figure}[!thb]\centering
\includegraphics[width=\textwidth]{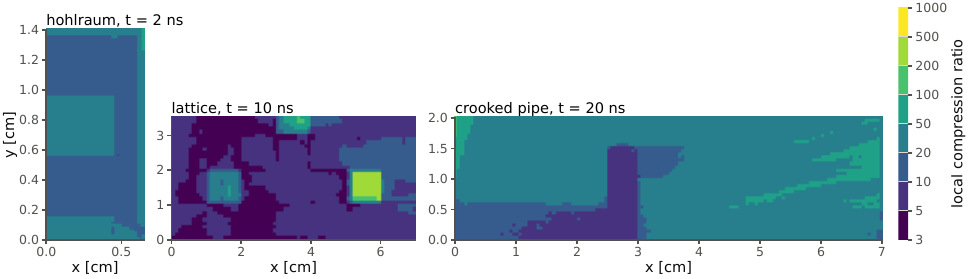}
\caption{Local compression ratio of the TT method ($S_{24}$, $\tol = 10^{-4}$).}\label{fig:compression-maps}
\end{figure}

\Cref{fig:compression-maps} further shows how compression varies in space for a representative time in each problem.

\subsection{Time to solution}\label{sec:results:time}

\begin{figure}[htb]\centering
\includegraphics[width=0.9\textwidth]{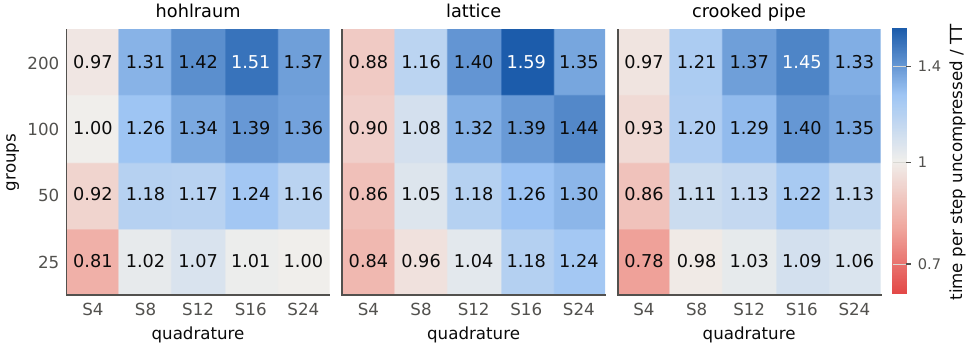}
\caption{Ratio of the time per step of the uncompressed method to the tensor method
($\tol = 10^{-4}$) for 50 time steps on one 112 core node.
Blue: the tensor method is faster.}\label{fig:matrix-time}
\end{figure}

Memory is the motivation for tensor methods, but a method that saves memory at a
large cost in time is of limited use in practice. \Cref{fig:matrix-time} shows the
ratio of the time per step of the uncompressed method to the tensor method over the
same matrix. Both methods use the same outer tolerance and need the same number of
sweeps per step, so the ratio compares the cost of a time step at equal iteration
counts. The tensor method is slower only with $S_4$, and with 25 groups at $S_8$, by
up to about $1.3 \times$. There the sweeps of the two methods cost the same, and the
difference comes from the LO solve and the second moment source, which run more slowly
on the fewer and larger MPI ranks of the tensor layout. At all other resolutions the
tensor method is faster, by 1.1 to 1.6 times, most with many directions and groups.
This is a genuine advantage of the tensor sweep: it processes far fewer element--sector
pairs than the uncompressed sweep processes element--direction pairs, it holds all
directions of a sector together, and it moves compressed rather than uncompressed data
through memory. 

\begin{figure}[htb]\centering
\includegraphics[width=0.9\textwidth]{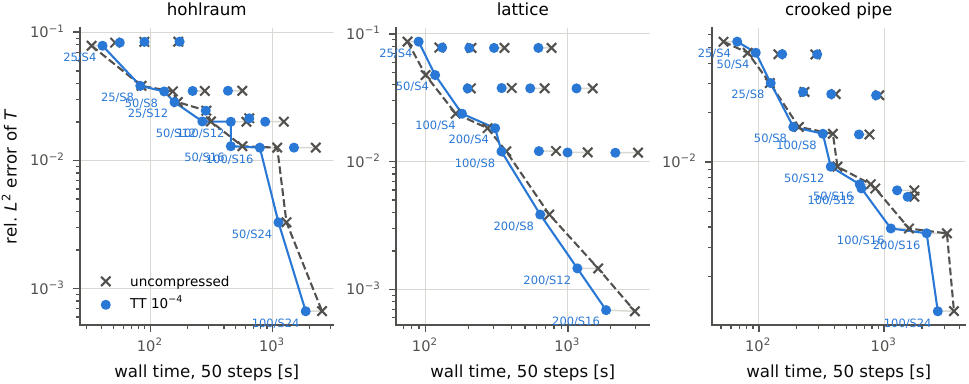}
\caption{Relative $L^2$ error of the temperature w.r.t. an uncompressed $G = 200$,
$S_{24}$ reference at the final time of 50 steps, plotted against wall clock time over the matrix of groups and quadratures. Gray lines join the uncompressed and the TT run of the same resolution; dashed (uncompressed) and solid (tensor) lines connect the fastest runs for a given error, labeled groups/quadrature.}\label{fig:acc-time}
\end{figure}

\begin{figure}[htb]\centering
\includegraphics[width=0.9\textwidth]{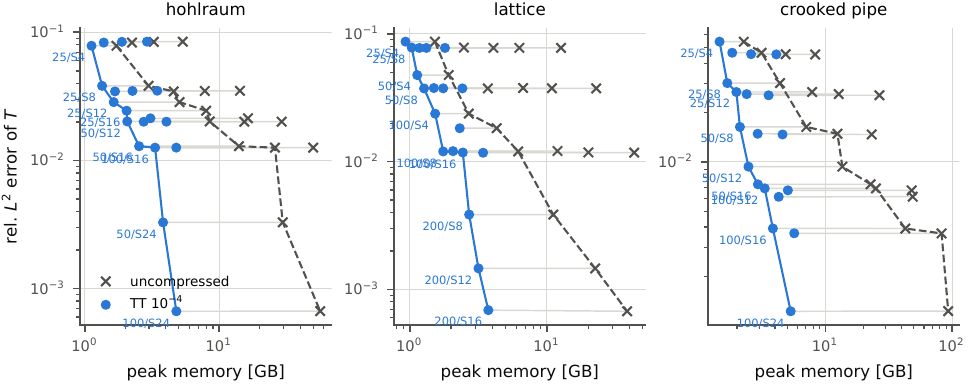}
\caption{Relative $L^2$ error of the temperature w.r.t. an uncompressed $G = 200$,
$S_{24}$ reference at the final time of 50 steps, plotted against the peak memory summed over all MPI ranks over the matrix of groups and quadratures. Lines connect the runs with the smallest memory for a given error, labeled groups/quadrature.}\label{fig:acc-memory}
\end{figure}

Speed per step does not account for accuracy, and the more relevant question is what
it costs to reach a given accuracy. \Cref{fig:acc-time,fig:acc-memory} show the
error of every run of the matrix against the finest uncompressed calculation ($G = 200$,
$S_{24}$), versus its wall clock time and its memory, with the fronts of the fastest
and the smallest runs for a given error of each method. At coarse resolutions the
discretization error dominates and the two methods coincide. As the required
accuracy increases, the tensor front moves ahead of the uncompressed front in time for
all three problems, reaching the finest accuracies $1.35 -1.6 \times$ faster. In memory,
the separation is much larger. At the finest accuracies the tensor method needs $10-18 \times$ less memory, and its memory grows only modestly with the accuracy, while that
of the uncompressed method grows by more than an order of magnitude. Note that the tensor
method gains precisely in the regime where accuracy requires many directions and
groups, which is the regime where the memory of the uncompressed method becomes
prohibitive.

The matrix runs cover only the first 50 time steps, in which the outer iteration
needs the most iterations. To confirm that the advantage of the tensor method persists
over a full transient at high resolution in space, angle and energy at once, we
ran the hohlraum with a $78\times168$ mesh, 100 groups and
$S_{16}$ (256 directions) to $t = 6$~ns, 1209 time steps, on one node with the layouts
of the matrix runs. \Cref{tab:full-hohlraum} summarizes the two runs. The tensor
method reaches the final time 1.34$\times$ faster with 6.5$\times$ less peak memory, at the
same number of outer iterations per step, so the gain is in the cost of its sweeps. Its intensity occupies less
than 8\% of the uncompressed intensity throughout the run, and its error against the uncompressed
solution remains at the level of the truncation tolerance over the whole transient,
$2.7\times10^{-4}$, $3.6\times10^{-4}$ and $5.6\times10^{-4}$ at 2, 4 and 6~ns.

  \begin{table}[!htb]\centering
  \caption{Comparison of uncompressed and tensor method on Hohlraum to $t = 6$~ns.}\label{tab:full-hohlraum}
  \begin{tabular}{lrrr}
  \toprule
   & uncompressed & tensor & uncompressed / tensor \\
  \midrule
  wall clock time [h]               & 4.30  & 3.21                 & 1.34 \\
  time per step [s]                 & 12.8  & 9.6                  & 1.34 \\
  outer iterations per step         & 2.60  & 2.60                 & 1.00 \\
  peak memory [GiB]                 & 24.3  & 3.76                 & 6.5  \\
  stored intensity / uncompressed          & 1     & 0.074                & 13.4 \\
  maximum TT rank                   & --    & 38                   & --   \\
  error at 6~ns                     & --    & $5.6\times10^{-4}$   & --   \\
  \bottomrule
  \end{tabular}
  \end{table}

\subsection{Parallel scaling}\label{sec:results:scaling}

The tensor sweep keeps the spatial parallelism of the uncompressed sweep
(\cref{sec:sweep:parallel}), and we test whether it also keeps its scalability. We
use all three problems with 100 groups and $S_{24}$, for 20 time steps, on nodes with
EDR InfiniBand. For weak scaling, we refine the mesh uniformly, which quadruples the
number of elements and halves the time step, from 28 cores to one node of 112 cores
to four nodes; for strong scaling, we run the once refined mesh on one to eight
nodes, up to 896 cores.

\begin{figure}[htb]\centering
\includegraphics[width=0.9\textwidth]{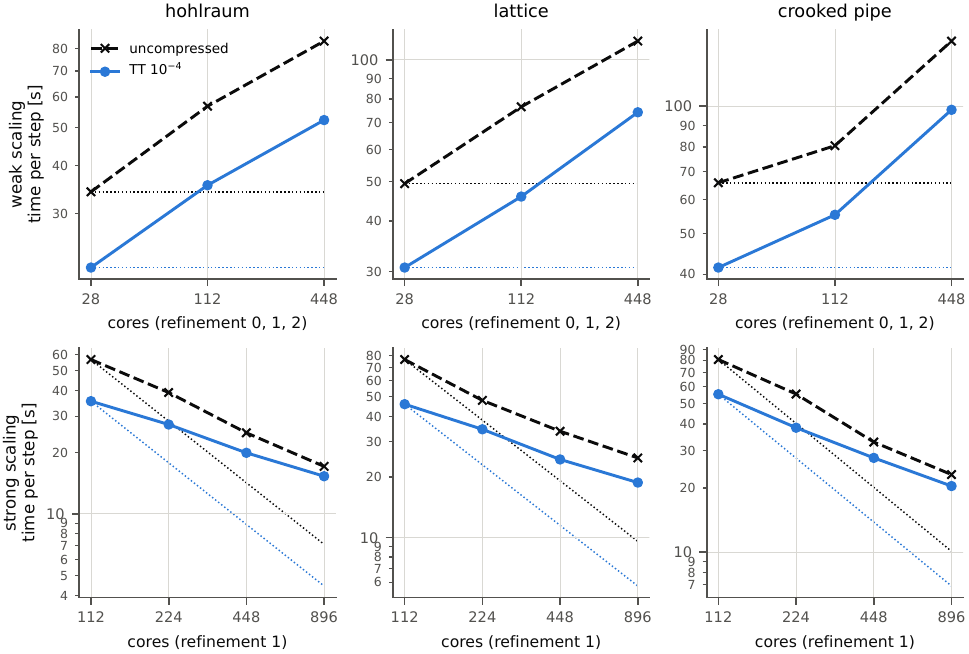}
\caption{Weak (top) and strong (bottom) scaling of the time per step, uncompressed and
tensor ($\tol = 10^{-4}$), with $G = 100$, $S_{24}$, and 20 time steps. Dotted: ideal scaling
from the smallest run of each method.}\label{fig:scaling}
\end{figure}

Neither transport sweeps nor the algebraic multigrid solvers typically used for
the LO system scale perfectly from one core to hundreds, and the relevant question
for a tensor method is whether it preserves the scalability of the classical method
upon which it is built \cite{adams2019provably,hanophy2019parallel,bienz2019reducing}. \Cref{fig:scaling} shows the time
per step of both methods. The tensor method is faster than the uncompressed method at every
core count, by a factor of 1.5 to 1.7 in the weak scaling runs, which use the same outer tolerance
and need the same number of sweeps per step, and it follows the
weak scaling of the uncompressed method closely. In absolute terms, the weak scaling
efficiency of both methods is modest, and much of the loss occurs already from 28 to
112 cores within a single node, before any network communication is involved. The LO
solve, although it scales worse than the sweep, takes only a few percent of a time
step in these runs, so the sweep determines the scaling of both methods.

In strong scaling, the TT method loses efficiency somewhat faster than the uncompressed
method, and its advantage in time shrinks from a factor of 1.5 to 1.7 on one node to
1.1 to 1.3 on eight nodes. This is to be expected from the granularity of the tensor
sweep. An element--sector pair holds all directions of a sector, so an MPI rank has
only a few pairs per wave front, against well over a hundred element--direction
pairs for the uncompressed sweep (\cref{sec:sweep:parallel}). As the elements per MPI rank
decrease, the uncompressed sweep still has enough independent work to keep its
threads busy and loses efficiency mainly to waiting for data from its neighbors,
whereas the tensor sweep runs out of independent element--sector pairs for its threads. The time it spends waiting on communication grows more slowly than for the uncompressed sweep,
yet its time per sweep decreases more slowly with the number of cores. Finer sectors
would trade some compression for concurrency, and the choice of sector size is a
natural parameter for tuning the method to strong scaling on larger core counts.

\begin{figure}[htb]\centering
\includegraphics[width=0.9\textwidth]{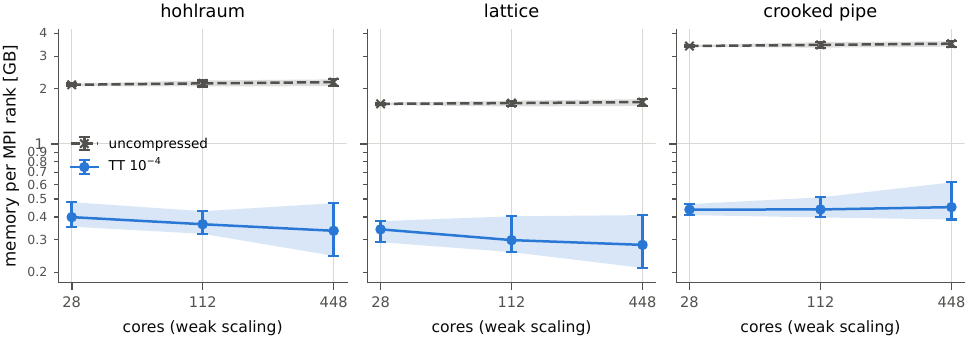}
\caption{Peak memory per MPI rank in the weak scaling runs: mean over the MPI ranks
(markers) and the range from the smallest to the largest MPI rank (bars and band).
The uncompressed method uses 4 threads per MPI rank and the tensor method 7, so an MPI rank
of the tensor method holds $1.75 \times$ as many elements.}\label{fig:scaling-memory}
\end{figure}

\Cref{fig:scaling-memory} shows the memory per MPI rank in the weak scaling runs.
The tensor method needs several times less memory per MPI rank,
although each of its MPI ranks holds more elements, and the memory remains nearly
constant as the problem grows, so the problem size that fits on a machine grows by
the same factor as the total memory saving. Observe, however, that the spread
between the MPI ranks with the smallest and the largest memory grows with
refinement, whereas memory of the uncompressed method is the same on every rank. The TT ranks adapt to the solution and are high only near fronts and
interfaces, while the mesh partition balances elements rather than TT ranks, so
some MPI ranks carry more of the compressed intensity, and likely more of the work, than others.
This imbalance also likely contributes to the weaker strong scaling of the tensor
method.

\subsection{Compression and ray effects}\label{sec:results:rays}

Ray effects are a well-known artifact of angular discretization in the discrete ordinates method \cite{lathrop1968ray}. In optically thin
regions, radiation travels along the discrete ordinate directions, which imprints
``rays'' in the numerical solution that only fade as the number of directions
grows. This is also the hardest case for a compression in angle, since the
intensity at a point in a near-void is sharply peaked in direction. We therefore
close with a problem designed to expose ray effects. Consider the 
$[0,4]^2$~cm square domain with a hot, optically thick square $[1.75,2.25]^2$~cm at its center. The source square has opacity $\sigma = 10^{2}$~cm$^{-1}$, density
$\rho = 10$~g/cm$^3$, and specific heat $c_v = 10^{14}$~erg/(g\,eV), with initial temperature 100~eV, while the
surrounding near-void has $\sigma = 10^{-3}$~cm$^{-1}$, $\rho = 0.01$~g/cm$^3$, and
$c_v = 10^{15}$~erg/(g\,eV), with initial
temperature 3~eV. Opacities are purely absorbing,
with no scattering, and are the same in every group. All four boundaries are
isotropic inflow boundaries with a Planckian intensity at 3~eV, and the initial
intensity is the local Planckian at the material temperature. The large heat
capacities keep the temperatures nearly constant, so the radiation field is a
nearly steady streaming pattern. We use 25 groups, logarithmically spaced on
$[10^{-2},10^{5}]$~eV; since the opacity is the same in every group, the energy
dependence is simple and the test concerns the angular compression alone. We use a $64\times64$ spatial mesh and take 10 backward Euler steps of
$\Delta t = 2\times10^{-11}$~s to a final time of $2\times10^{-10}$~s. Quadratures
range from $S_8$ to $S_{96}$ (9216 directions), and error is measured against an
uncompressed $S_{96}$ solution at the final time.

\begin{figure}[t]\centering
\includegraphics[width=0.9\textwidth]{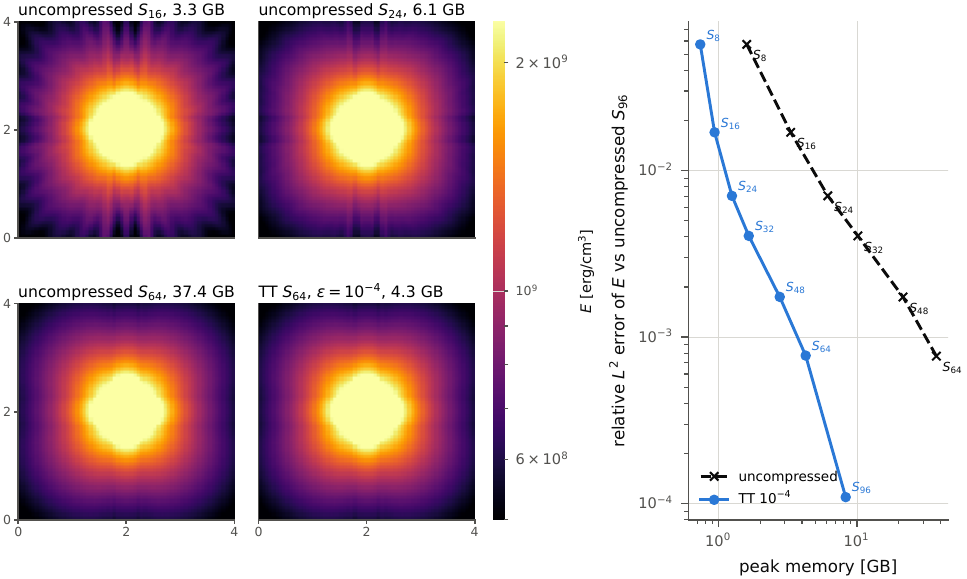}
\caption{Near-vacuum source at $t = 0.2$~ns. Left: radiation energy density of the
uncompressed method with $S_{16}$, $S_{24}$, $S_{64}$, and the TT method ($\tol = 10^{-4}$) with
$S_{64}$, on one log color scale fitted to the far field. Right: relative $L^2$
error of the energy density against the uncompressed $S_{96}$ solution versus peak memory,
for quadratures from $S_8$ to $S_{96}$.}\label{fig:vacuum}
\end{figure}

\Cref{fig:vacuum} shows the radiation energy density for several quadratures, and the
error of each run against the uncompressed $S_{96}$ solution versus its memory. With coarse
quadratures, rays are visible throughout the far field, and they fade as the
quadrature is refined. The
tensor method reproduces the uncompressed solution of the same quadrature to within the
truncation tolerance at every quadrature, so it inherits the ray effects of
$S_N$, but its ranks still grow only slowly with the number of directions. Refining the
quadrature then adds many more entries to the uncompressed intensity than rank to the tensors,
and the fraction of the uncompressed intensity that the tensors store decreases as the
quadrature is refined, even in this streaming-dominated problem. The tensor method
thus makes high angular resolution affordable in memory. The uncompressed solutions with $S_{16}$ and
$S_{24}$, which bracket the memory of the TT method with $S_{64}$, still show
rays, while the tensor solution is indistinguishable from the uncompressed $S_{64}$ solution,
which needs about $9\times$ the memory. In calculations with high resolution/accuracy requirements, the uncompressed method
needs roughly an order of magnitude more memory than the tensor method. Ray effects have been addressed by, e.g., modifying the
quadrature through rotation \cite{camminady2019rotation} or adding artificial scattering \cite{frank2019ray}. Here, compression 
makes finer angular quadrature more affordable.

\section{Conclusions}\label{sec:conclusions}

We have developed an implicit TT approach for multigroup TRT that compresses the intensity independently on each element
while keeping the structure of a classical sweep-based HOLO method. The intensity on each element and sector of
directions is a TT over the element DOFs, polar, azimuthal, and group indices, and the
transport sweep solves and compresses these element-local tensors in the causal order of
the uncompressed sweep. The global mesh-element index remains outside the tensor factorization,
so the sweep retains a sequence of small element-wise transport solves and the
spatial parallelism of the uncompressed method. Making the method robust required care beyond the
compression itself, including normalization with respect to energy groups before TT truncation, a positivity treatment applied to every local solve, clipping of
the inflow traces, an outer tolerance tied to the truncation
tolerance, and Anderson acceleration limited against truncation noise with a Picard
fallback. In the tested problems, the temperature error relative to the uncompressed
method decreases approximately in proportion to the TT truncation
tolerance over most of the tested range.

On four multigroup, multimaterial problems with near-void cavities, thick walls,
line opacities, ray effects, and strongly anisotropic radiation, the TT method compresses the intensity to a few percent of its
uncompressed size, while introducing compression error below the angular and temporal discretization
error of the uncompressed method. Compared with a state-of-the-art uncompressed sweep-based
moment method that shares the same discretization, solvers and optimizations, the
TT method is as fast as the uncompressed method on small problems and up to $1.6 \times$ faster per time step on problems that fill a node, and shares the weak scaling behavior of the uncompressed method out to hundreds of cores. Strong scaling results are slightly weaker for the TT method, as expected from the smaller set of element--sector pairs to sweep over. In general, memory saving grows with the number of directions and groups, and for fine resolution the TT method can match the accuracy of the uncompressed method while reducing the total memory of the program by more than an order of magnitude. Future work will consider load balancing the adaptive TT ranks, along with extensions to 3D and coupled physics.

\section*{Acknowledgments}
The authors would like to acknowledge Sam Jones for helpful early discussions and Samuel Olivier, the developer of the Allium library. This work was supported by the DOE Office of Advanced Scientific Computing Research Applied Mathematics program through Contract No. 89233218CNA000001. W.A.S. wishes to acknowledge support provided by the U.S. Department of Energy through the Nicholas C. Metropolis Postdoctoral Fellowship under the Laboratory Directed Research and Development program at Los Alamos National Laboratory. OpenAI's ChatGPT and Claude Opus 5.5 were used for code development and during the preparation of this manuscript; the authors take full responsibility for the manuscript. Los Alamos National Laboratory report number LA-UR-26-31243.

This work was performed under the auspices of the U.S. Department of Energy by Lawrence Livermore National Laboratory under Contract DE-AC52-07NA27344 and was supported by the LLNL-LDRD Program under Project No. 25-ERD-027. LLNL-JRNL-2027732-DRAFT.

\bibliographystyle{plainnat}
\bibliography{refs}

\end{document}